\documentclass[11pt,reqno]{amsart}
\usepackage[a4paper,bindingoffset=0.1in,left=1.2in,right=1.3in,top=1.4in,bottom=1.5in,footskip=.25in]{geometry}
\usepackage{indentfirst,amssymb,amsfonts,amsmath,amsthm}    
\usepackage{newtxtext,newtxmath}
\usepackage{setspace}
\usepackage{times}
\usepackage[utf8]{inputenc}
\usepackage[T1]{fontenc}
\usepackage{verbatim}
\usepackage{hyperref}
\hypersetup{colorlinks=true, linkcolor=blue,citecolor=blue, urlcolor=blue}
\usepackage{mathtools}
\numberwithin{equation}{section}

\newtheorem{thm}{Theorem}[section]
\newtheorem{defin}{Definition}[section]
\newtheorem{prop}{Proposition}[section]
\newtheorem{lem}{Lemma}[section]

\newtheorem{rema}{Remark}[section]

\newtheorem*{theorem_B}{Theorem QNH-1}
\newtheorem*{theorem_B'}{Theorem QNH-2}
\newtheorem*{theorem_B''}{Theorem QNH-3}
\newtheorem*{theorem_C}{Theorem BI}
\newtheorem*{theorem_Y}{Corollary BI}

\newtheorem*{theorem_C'}{Theorem BI-3}
\newtheorem*{theorem_D'}{Theorem BI-4}

\DeclareMathOperator{\gkdim}{GK-dim}
\DeclareMathOperator{\id}{id}

\DeclareMathOperator{\rk}{rk}
\DeclareMathOperator{\hm}{Hom}

\DeclareMathOperator{\kk}{\mathbb{K}}

\DeclareMathOperator{\aut}{Aut}

\DeclareMathOperator{\kn1}{K_{1,\Lambda}^{P,Q}(\kk)}

\begin{document}
\setcounter{page}{1} 

\baselineskip .65cm 
\pagenumbering{arabic}
\title[modules over  Odd
dimnsional EUCLIDEAN SPACES]{    Bernstein-type inequalities and non-holonomic modules over  Odd
dimnsional EUCLIDEAN SPACES  }
\author [Sugata Mandal~and~Ashis Mandal]{ Sugata Mandal, Ashis Mandal}
\address {\newline Sugata Mandal, \newline Indian Institute of Technology Kanpur, \newline Kalyanpur. Kanpur -208 016, Uttar Pradesh, India.
\newline Ashis Mandal, 
\newline Indian Institute of Technology Kanpur, \newline Kalyanpur. Kanpur -208 016, Uttar Pradesh, India.
 }
\email{\newline \href{mailto:gmandal1961@gmail.com}{gmandal1961@gmail.com};\href{amandal@iitk.ac.in}{amandal@iitk.ac.in}}
\subjclass[2020]{Primary 16P90, 16D60;
Secondary 16T20, 16P60, 16S35,16S85.}
\keywords{Simple Module, Ambiskew Polynomial Ring, Gelfand-Kirillov Dimension, {Bernstein's inequality}, {Non-holonomic modules}, {Quantized Euclidean space;}}
\begin{abstract}
 We establish Bernstein-type inequalities for a fairly  general class of quantum algebras 
 $ K_{n,\Lambda}^{R,S,\lambda}$ introduced by K. R. Goodearl and  S. Launois that include odd dimensional Euclidean spaces, quantum Heisenberg enveloping algebra. 
 The Krull and global dimensions of certain further localizations of $ K_{n,\Lambda}^{R,S,\lambda}$ are computed. Furthermore, we   construct examples of non-holonomic simple modules over the quantum Heisenberg enveloping algebra   $K_{1,\Gamma}^{R,S,\lambda}$. 
\end{abstract}
\maketitle
\section{Introduction}\label{introduction}
Throughout this article, a module always means a right module and \(\mathbb K\) denotes an arbitrary field. The Gelfand--Kirillov dimension of a nonzero finitely generated $A_n(\mathbb{C})$-module is bounded below by $n = \frac{1}{2}(\gkdim(A_n(\mathbb{C}))$ where $A_n(\mathbb{C})$ is the $n$-th Weyl algebra over the field $\mathbb{C}$ -  a fact commonly known as the Bernstein's inequality (B.I) \cite{bi}.   It plays a key role in the theory of $D$-modules (\cite{sc}). %In what follows a module always means a right module and $\mathbb K$ an arbitrary field.\\
Subsequently, an analog of Bernstein's inequality was established for quantized Weyl algebras $A_n^{\overline{q},\Lambda}$, which were introduced by Maltsiniotis \cite{gm} in the framework of noncommutative differential calculus as $q$ analogs of the classical Weyl algebras. In particular, it was shown in \cite{ed, nf, rigal} that the inequality holds for a certain simple localization $B_n^{\overline{q},\Lambda}$ of $A_n^{\overline{q},\Lambda}$ and consequently extends to the subclass of $\mathcal{Z}$-torsion-free $A_n^{\overline{q},\Lambda}$-modules (e.g., \cite[Section 2.8]{dj}), where $\mathcal{Z}$ denotes the multiplicative Ore set generated by the normal elements $z_i$. Specifically, if no $q_i$ is a root of unity then any nonzero finitely generated $\mathcal{Z}$-torsion-free $A_n^{\overline{q},\Lambda}$-module $M$ satisfies $$\gkdim(M) \ge n = \frac{1}{2}\,\mathrm{GKdim}(A_n^{\overline{q},\Lambda})$$. More recently, Bernstein-type inequalities were extended in \cite{asss} to the class of algebras $K_{n,\Gamma}^{P,Q}(\mathbb{K})$ introduced by Horton \cite{kl}, which includes graded quantum Weyl algebras, quantum symplectic spaces, quantum Euclidean spaces, and quantized Heisenberg algebras.
 In particular, if $p_i = 1$ for all $1 \le i \le n$ and no $q_i$ is a root of unity, then every non-zero finitely generated $\mathcal{Z}$-torsion-free $K_{n,\Gamma}^{P,Q}(\mathbb{K})$-module $M$ satisfies 
$$
\gkdim(M) \ge n = \frac{1}{2} \gkdim(K_{n,\Gamma}^{P,Q}(\mathbb{K}))$$,
whereas if $q_i = 1$ for all $1 \le i \le n$ and no $p_i$ is a root of unity for $1 \le i \le n-1$, then 
$$
\gkdim(M) \ge n - 1 = \frac{1}{2} (\gkdim K_{n,\Gamma}^{P,Q}(\mathbb{K})) - 1$$ (see \cite[Theorem BI-1, Theorem BI-2]{asss}).

The Bernstein inequality also gives rise to the notion of holonomic modules, which is closely related to maximally overdetermined systems of partial differential equations (cf. \cite{skk73}). More precisely, modules that attain the lower bound in the Bernstein inequality are called holonomic.
More generally, if $X$ is a smooth affine variety and $M$ is a finitely generated module for $\mathcal{D}(X)$, the algebra of differential operators on $X$, then \[\gkdim(M) \ge \dim(X),\] and $M$ is called holonomic if equality holds (see \cite[Theorem~4.3]{mcr}). Moreover,  an analogous inequality, known as Gabber's inequality, holds for Lie algebras: let $\mathfrak{g}$ be an algebraic Lie algebra over an algebraically closed field of characteristic~$0$, and $M$ a non-zero finitely generated $U(\mathfrak{g})$-module. Then
\[
\gkdim(M) \ge \frac{1}{2} \gkdim\bigl(U(\mathfrak{g}) / \operatorname{Ann}(M)\bigr)
\]
 (see \cite[Theorem~9.11]{kl}).

There is a reasonably good understanding of the holonomic simple modules.
%They were known since the inception of this theory.
%ref
In contrast, non-holonomic simple modules over the $n$-th Weyl algebra remained unknown for some time, until the first examples appeared in \cite{st}. After this, more systematic methods for constructing non-holonomic simple modules were put forward by Bernstein and Lunts~\cite{bj}.
In this article, we establish Bernstein-type inequalities and construct non-holonomic simple modules for  a broad class of algebras $K_{n,\Lambda}^{R,S,\lambda}(\mathbb{K})$, including multiparameter versions of odd-dimensional quantum Euclidean spaces and quantum Heisenberg enveloping algebra   defined in \cite{sm,ks}. This multiparameter quantized algebra $K_{n,\Lambda}^{R,S,\lambda}(\mathbb{K})$ was constructed by Goodearl and Launois in \cite{ks}, while the even-dimensional Euclidean spaces and quantum Heisenberg enveloping algebras were constructed by Horton and Oh in \cite{kh,oh2008}.

\par Let $ R:= (r_1,\ldots, r_n) $ and $ S:=(s_1,\ldots,s_n)$ be $n$-tuples of elements of $\mathbb{K}^{*}$ such that $ r_i \neq s_i~~\mbox{for}~\ \ 1\leq i\leq n$. Given such $R,S$ and a multiplicatively antisymmetric $n \times n$ matrix $\Lambda=(\lambda_{ij})$, let $\lambda \in \mathbb{K}^{\ast}$ and assume that each $r_i$  has a square root in $ \mathbb{K}$. We define $K_{n,\Lambda}^{R,S,\lambda}(\mathbb{K})$ as the $\mathbb{K}$-algebra generated by the variables $z_0,x_1,y_1,\ldots,x_n,y_n$ subject to the following relations:
\begin{align*}
    z_0y_i&=r_i^{1/2}y_iz_0 && \forall\ i,\\
    z_0x_i&=r_i^{-1/2}x_iz_0 && \forall\ i,\\
    x_ix_j&=s_ir_j^{-1}\lambda_{ij}x_jx_i&& i<j,\\
    y_iy_j&=\lambda_{ij}y_jy_i && i<j,\\
    x_iy_j&=r_j\lambda_{ij}^{-1}y_jx_i &&  i < j,\\  x_iy_j&=s_j\lambda_{ij}^{-1}y_jx_i && i > j, \\
    x_iy_i-s_iy_ix_i&=\sum_{l=1}^{i-1}(s_l-r_l)y_lx_l + \lambda z_0^2 && \forall\ i.
\end{align*}
                                                        
Henceforth, for simplicity, we shall denote $K_{n,\Lambda}^{R,S,\lambda}(\mathbb{K})$ as $K_n$, whenever there is no risk of confusion. 
 The algebra $K_n$ can be presented as an iterated skew polynomial ring twisted by automorphisms and derivations (e.g., \cite[Section 1]{sm}) and consequently is an affine noetherian domain. The family of ordered monomials $\{z_0^{a}y_1^{b_1}x_1^{c_1}\cdots y_n^{b_n}x_n^{c_n}:a,b_i,c_i\geq 0\}$ forms a $\mathbb{K}$-basis (\cite{sm}).
The normality of the element $w_0:=\lambda z_0^2$ is immediate.
Moreover, we will show in Section \ref{iteration} that the elements
\[
w_i:=\sum\limits_{l\leq i}(s_l-r_l)y_lx_l+\lambda z_0^2
\]
for $1\leq i\leq n$ are also normal in $K_n$ and that
$w_0,w_1,\ldots,w_n$ satisfy the following commutation relations:
\begin{equation}\label{relation-zi}
    w_iw_j=w_jw_i \quad   \text{for all\ \ $0\leq i,j\leq n$}.
\end{equation}
 Moreover,
\begin{equation}\label{relation-yi}
    w_jy_i=\begin{dcases}r_iy_iw_j \quad
    &\text{when $j <i$}\\
    s_iy_iw_j \quad &\text{when $j \geq i$}
\end{dcases}    
\end{equation} and 
\begin{equation}\label{relation-xi}
    w_jx_i=\begin{dcases}r_i^{-1}x_iz_j \quad &\text{when $j <i$}\\
    s_i^{-1}x_iw_j \quad  &\text{when $j \geq i$.}
\end{dcases}
\end{equation}
Let $\mathscr{W}:=  \{z_0^{j_0}w_1^{j_1},\ldots,  w_n^{j_n}: j_i \in \mathbb{N}_{0}\}$. Clearly $\mathscr{W}$ is an Ore subset in $K_n$. In Section \ref{localization-Kn} we show that $\gkdim(K_n) =2n+1$. 
As in \cite{kh}
 we will assume throughout that $r_is_{i}^{-1}$ is not a root of unity for each $i \in \{1,\ldots,n \}$.

 The standard single-parameter quantum Euclidean $(2n+1)$-space
$\mathcal{O}_q(\mathfrak{o}\mathbb{K}^{2n+1})$ can be obtained
from $K_{n,\Lambda}^{R,S,\lambda}(\mathbb{K})$ by choosing
$r_i=q^{-2}$, $s_i=1$, $\lambda_{ij}=q^{-1}$ for $i<j$
and $\lambda=(q-1)q^{n-\frac{1}{2}}$, together with an
appropriate change of variables
(see \cite[Sections~2.1, 2.2]{musson1993},
\cite[Example 5]{oh1997}, or \cite[Example 1.5]{kh}). Note that, the element $w_n$ is central in this case.
Another important case arises when $\lambda=1$ and
$r_i=1$ (with $r_i^{1/2}=1$) for all $1\leq i\leq n$.
Under this choice of parameters, $w_0$ is a central element of
$K_{n,\Lambda}^{R,S,\lambda}(\mathbb{K})$, and the quotient algebra
$K_{n,\Lambda}^{R,S,\lambda}(\mathbb{K})/\langle w_0-1\rangle$
is isomorphic to the multiparameter quantized Weyl algebra
$A_n^{S,\Lambda}(\mathbb{K})$ (see, e.g., \cite[Section~2.6]{bg2002}).

In this article, we establish the following Bernstein-type inequalities for the case $s_i=1$ for all $1\leq i\leq n$.

 \begin{theorem_C}
  Suppose that $s_i=1$ and no $r_i$ is a root of unity   $1\leq i \leq n-1$. Let $M$ be a nonzero finitely generated module over $K_n$ that is not a $\mathscr{W}$-torsion module, then \[ \gkdim (M) \geq n = \frac{\gkdim(K_n) -1}{2} .\] 
\end{theorem_C}
The following corollary is an immediate consequence of the preceding theorem; nevertheless, we provide a shorter proof in a later section.
\begin{theorem_Y}
       Suppose that $ q $ is not a root of unity. Let $M$ be a nonzero finitely generated module over $\mathcal{O}_q(\mathfrak{o}\mathbb{K}^{2n+1})$ that is not a $\mathscr{W}$-torsion module, then \[ \gkdim (M) \geq n = \frac{\gkdim(\mathcal{O}_q(\mathfrak{o}\mathbb{K}^{2n+1})) -1}{2} .\] 
\end{theorem_Y}

%Our next main result concerns the existence of non-holonomic simple modules over $K_n$ when $n = 1$ (that is, $K_1 = \kn1$).
We now turn our attention to the case $n=1$, that is, $K_1 = \kn1$. In this case, the defining relations of $K_n$ reduce to\begin{equation*}z_0 y_1 = r_1^{1/2} y_1 z_0, \quad z_0 x_1 = r_1^{-1/2} x_1 z_0, \quad x_1 y_1 - s_1 y_1 x_1 = \lambda z_0^2.\end{equation*}
Under the transformation $x := -s_1 x_1$, $y := y_1$, and $z := \lambda z_0^2$, the subalgebra generated by $\{x_1, y_1, z_0^2\}$ is isomorphic to the two-parameter quantum Heisenberg enveloping algebra $\mathcal{H}_{p,q}$ (see \cite{jg}) with parameters $p = r_1$ and $q = s_1^{-1}$.
Thus, the subalgebra of $K_n$ generated by $x_i,y_i$ $(1\leq i\leq n)$ and $w_0=\lambda z_0^{2}$ may be viewed as a natural
multiparameter higher-rank generalization of
$\mathcal{H}_{p,q}$.  In \cite{jg}, Jason Gaddis introduced this algebra $\mathcal{H}_{p,q}$ and studied prime ideals in $\mathcal{H}_{p,q}$ and related algebras. In the dependent parameter case, assuming $p$ and $q$ are not roots of unity, the algebra $\mathcal{H}_{p,q}$ has a simple factor ring which generalizes the Hayashi–Weyl algebra (see \cite[Theorem 6.5]{jg}). In the inverse parameter case, i.e., when $p = q^{-1}$, denote this algebra by $\mathcal{H}'_q$. This algebra was studied in \cite{ks, jg}, where it was shown that every nonzero prime ideal of $\mathcal{H}'_q$ contains $z$ (see \cite[Proposition 4.1]{jg}). Later, irreducible representations were studied for this algebra in \cite{besuso}.

%\textbf{In this article, we also aim to establish results for the algebra $K_n$ analogous to those presented below.}

%\textbf{Theorem } \cite[Theorem 1.1]{stafford1978}
%There exists a cyclic, maximal right ideal $aA_n$ in $A_n$. In particular, the simple $A_n$-module $N = A_n/aA_n$ has Gelfand--Kirillov dimension $2n - 1$.

%\medskip

%\textbf{Corollary} \cite[Corollary 1.2]{stafford1978}
%Let $\alpha = x_1 + y_1 x_2 y_2 + x_2 + y_2 \in A_2$ and $M = A_2/\alpha A_2$. Then $M$ is a simple $A_2$-module such that
%\[
%M \otimes_{C[x_1,x_2]} C[x_1^{\pm 1}, x_2]
%\]
%is not finitely generated as a right $A_2$-module.

%\medskip

%\textbf{Corollary } \cite[Corollary 1.3]{stafford1978}
%$\operatorname{Ext}^1_{A_n}(M,M)$ is an infinite-dimensional $C$-vector space.

  In this article, under a mild assumption on the multiparameters, we establish the existence of non-holonomic simple modules over the  two paramter version of quantum Heisenberg algebra  $K_{1,\Lambda}^{R,S,\lambda}$ as well as  of its certain localizations, providing explicit constructions of such modules.

%For any subset $S \subseteq \mathbb{K}^*$, let $\langle S \rangle$ denote the subgroup of the multiplicative group $\mathbb{K}^*$ generated by $S$. \textcolor{red}{check:In particular, for elements $r, s \in \mathbb{K}^*$, the condition $r^{1/2} \notin \langle s \rangle$ and $s \notin \langle r^{1/2} \rangle$ means that neither element is an integer power of the other.}\par
Set
 \begin{equation}\label{definf}
     f:= z_{0}w_{1}  y_1 +1.
 \end{equation}
 Let \[ M_{K}(f):= {K_1}/{K_1 \cap fC_1} ~~~~~~~~~~~ \text{and}~~~~~~~  M_B(f):= {B_1}/{B_1} \cap fC_1,\]
where $B_1$ denotes the localization of $K_1$ at the Ore subset $\mathcal{W}$ is generated by the elements $z_0,w_1$, while $C_1$  denotes further localization (see Sections~\ref{localization-Kn}  for details).
\begin{theorem_B}
Let $r_1, s_1 \in \mathbb{K}^*$ such that  $r_1^{1/2}$ and $s_1$ are multiplicatively independent. Then the $B_1$-module $M_{B}(f)$ is simple and has GK-dimension $2$.
\end{theorem_B}
\begin{theorem_B'}
Let $r_1, s_1 \in \mathbb{K}^*$ such that  $r_1^{1/2}$ and $s_1$ are multiplicatively independent.. Then the $K_1$-module $M_{K}(f)$ is simple and has GK-dimension $2$.
\end{theorem_B'}
 This articleis organized as follows: Section 2 recalls the notion of an ambiskew polynomial ring due to D.~Jordan~\cite{dj}. In Section 3 we discuss certain localizations and further localizations for the algebras $K_n$. Section 4 is devoted to the preliminaries on the modules over a quantum torus (that occurs as a further localization of $K_n$) and presents some key results concerning their GK dimensions.  Section 5 is devoted to the proof of Theorem BI, which involves computing the Krull  dimensions of quantum tori arising as localizations of $K_n$, a shorter proof of Theorem BI in certain special case, and the construction of non-holonomic simple modules over $K_1$. Section 6 is devoted to some concluding remarks and some open questions concerning the existence of non-holonomic simple modules.
\section{Iterated Ambieskew polynomial structure of $K_n$}\label{Iterated Ambieskew polynomial structure of}
The simplicity of our approach relies on the fact that our algebras fit into the framework of an iterated ambiskew polynomial ring as defined in \cite{dj}. We briefly recall this construction below, referring to \cite{dj} for further details. 
\subsection {The construction of ambiskew polynomial rings}
\label{ambiskew-poly-ring}

Let $ A$ be an affine domain over $ \kk $. Suppose $u$ is a normal element of $ A $ inducing the automorphism $ \gamma $ of $A$ with $ua=\gamma(a)u$ for all $a\in A$. Let $\alpha $ be a $\kk$-automorphism of $A$ commuting with $ \gamma $ and let $ \beta := \gamma \alpha^{-1}$. Let $\rho\in \mathbb{K}^{*}$. From this data a $\kk$-algebra $R=R (A,u,\alpha,\rho )$ was constructed in \cite{dj}  as follows: Let $A[y;\alpha]$ denote the skew polynomial ring over $A$. Extend $\beta$ to a $\mathbb{K}$-algebra automorphism on $A[y;\alpha]$ by setting $\beta(y)=\rho y$. Then there exists a $\beta$-derivation $\delta$ on $A[y;\alpha]$ such that $\delta(A)=0$ and $\delta(y)=u - \rho\alpha(u)$. Then
$ R $ is the iterated skew-polynomial ring $A[y;\alpha][x;\beta,\delta]$. Thus, 
\begin{equation}\label{rho}
  y a= \alpha(a) y,\quad x a= \beta(a) x,\quad xy-\rho yx = u - \rho\alpha(u),\ \ \forall\ \ a\in A.  
\end{equation}

Let us define $z:=xy
-u=\rho(yx-\alpha(u))$. We can easily verify that 
\begin{equation}\label{action-in-A}
 za=\gamma(a)z \quad \text{for all $a\in A$},
 \end{equation}
 \begin{equation}\label{action-in-x}
  zy=\rho yz   
 \end{equation}
 and 
 \begin{equation}\label{action-in-y}
    zx=\rho^{-1}xz. 
 \end{equation}
 Thus $z$ is a normal element in $R$ inducing an automorphism $\theta$ of $R$ such that $\theta(a)=\gamma(a), \theta(x)=\rho^{-1} x$ and $\theta(y)=\rho y$. We shall call $z$ the Casimir element of $R$. This process can be iterated by taking $z$ as the normal element for the next stage.
\subsection{$K_n$ as an iterated ambiskew polynomial ring}\label{iteration} Now we will show that the algebra $K_n$ can be constructed by iteratively applying the construction presented in \ref{ambiskew-poly-ring}. We take $u:=\frac{w_0}{1-s_1r_{1}^{-1}}$. Since $ w_0 $ is a normal element of $ K_0$ it follows that  $u$ is also a normal element of $K_0$ and induces the automorphism $ \gamma $ of $K_0$ such that $\gamma$ is simply the identity map $\id_{K_0}$.
Also, there is a $\kk$-automorphism $\alpha$ of $K_0$ such that $\alpha(z_0) = r_1^{-\frac{1}{2}}z_0$.
Observe that $\alpha(u)=r_1^{-1}u$ and  $ \alpha \gamma = \gamma \alpha $. If $ \beta = \gamma \alpha^{-1}$ then \[ \beta(z_0) = r_1^{\frac{1}{2}}z_0
.\]
In \eqref{rho}, take $ \rho := s_1$ and write $ x_1$ and $ y_1 $ for $ x $ and $ y
$ respectively. Then $\beta (y_1)=s_1y_1$ and 
        \[\delta(y_1)=u - \rho \alpha(u)=(1-s_1r_1^{-1}) u= \lambda z_0^{2}.\]
 Thus 
\begin{align*}
       y_1 z_0 = r_1^{-{1/2}}z_0 y_1, \quad
       x_1 z_0 = r_1^{{1/2}}z_0 x_1, \quad x_1y_1 = s_1 y_1x_1 + \lambda z_0^2.
   \end{align*}

These are precisely the  relations required in $K_1$. Then the Casimir element is \[z=s_1(y_1x_1 - \alpha(u))=s_1(y_1x_1 - r_1^{-1} \frac{\lambda  z_0^{2}}{1-s_1r_1^{-1}}\big)=\frac{s_1}{s_1-r_1}((s_1 -r_1)y_1x_1 + \lambda z_0^2)).\]

In view of \cite[Remark 2.2]{dj} we may scale $z$, viz.
$$ w_1 :=\frac{(s_1 - r_1)}{s_1}z= (s_1 -r_1)y_1x_1 + \lambda z_0^2.$$
 Then $ w_1$ is normal in $K_1$ and  by \eqref{action-in-A}-\eqref{action-in-y}
 \[ w_1 y_1 = s_1  y_1 w_1, \quad w_1 x_1 = s_1^{-1} y_1 z_1 \quad \text{and} \quad w_1 w_0 = w_0 w_1.\] 
 %where we take $w_0:=u= \lambda z_0^{2}$.
Since $ \alpha(w_0) = r_1^{-1} w_0$ therefore by the Lemma of   \cite[Section 2.4]{dj}, $ w_0$ is normal in $K_1$ with $$ w_0 y_1 = r_1 y_1w_0 \quad \text{and} \quad w_0 x_1 = r_1^{-1} x_1 w_0 .$$

Suppose that $K_m$ has been constructed such that  the elements $$w_{i}:=\sum\limits_{l\leq i}(s_l- r_l) y_lx_l + \lambda z_0^2, \quad 0\leq i \leq m$$ are normal and satisfy the  commutation relations \cite[Lemma 3.1]{kh} 
\begin{equation}\label{eq-zi}
    w_iw_j=w_jw_i \quad   \text{for all\ \ $0\leq i,j\leq m$},
\end{equation}
\begin{equation}\label{eq-yi}
    w_jy_i=\begin{dcases}r_iy_iz_j \quad
    &\text{when $j <i$}\\
    s_iy_iw_j \quad &\text{when $j \geq i$}
\end{dcases}    
\end{equation} and 
\begin{equation}\label{eq-xi}
    w_jx_i=\begin{dcases}r_i^{-1}x_iw_j \quad &\text{when $j <i$}\\
    s_i^{-1}x_iz_j \quad  &\text{when $j \geq i$.}
\end{dcases}
\end{equation}
Then we can construct $K_{m+1}=K_{m+1}(K_{m},u,\alpha,\rho)$ from $K_{m}$, where $\rho:=s_{m+1}$, \[ u:=({1- s_{m+1}r_{m+1}^{-1})}^{-1}{(\displaystyle \sum _{l\leq m} (s_l - r_l)y_lx_l}+  \lambda z_{0}^2) =({1- s_{m+1}r_{m+1}^{-1})}^{-1}w_m\]  is a 
normal element in $K_{m}$ (by the induction hypothesis) and  $\alpha$ is the $\kk$-automorphism (easily verified) of $K_{m}$ such that \[ \alpha(z_0)= r_{m+1}^{-1/2}z_{0}, \quad \alpha(y_i) =  \lambda_{m+1,i}y_i \quad \text{and} \quad \alpha(x_i) = r_{m+1}^{-1} \lambda_{i,m+1} y_i,\ \ 1\leq i\leq m.\]
Substituting $y_{m+1}$ and $x_{m+1}$ for $y$ and $x$ in \eqref{rho}, we obtain for $1 \leq i \leq m$:
\begin{align*}
       x_{m+1} x_i &= s_{i}^{-1} r_{m+1}\lambda_{{m+1},i} x_i x_{m+1}, & x_{m+1} y_i &= s_i \lambda_{i,{m+1}} y_i x_{m+1},\\
       y_{m+1} y_i &= \lambda_{{m+1},i} y_i y_{m+1}, & y_{m+1} x_i &= r_{m+1}^{-1} \lambda_{i,m+1} x_i y_{m+1},\\
       &&x_{m+1}y_{m+1}&-s_{m+1} y_{m+1} x_{m+1}=  \displaystyle \sum_{l=1}^{m} (s_l - r_{l}) y_l x_l +\lambda z_0^{2}.
   \end{align*}
These are precisely the extra relations required, in addition to those of $K_m$. For the Casimir element we obtain  \[z=s_{m+1}(y_{m+1}x_{m+1} - \alpha(u))= \frac{s_{m+1}}{(s_{m+1} - r_{m+1})}\big((s_{m+1} - r_{m+1})y_{m+1}x_{m+1} + \displaystyle \sum _{l\leq m} (s_l - r_l)y_lx_l +\lambda z_0^{2}\big).\]
We define
$$w_{m+1}:=\frac{s_{m+1} - r_{m+1}}{s_{m+1}}z= \displaystyle \sum _{l\leq m + 1} (s_l - r_l)y_lx_l + \lambda w_0^{2}$$ of $K_{m+1}$.
 Then, $w_{m + 1}$ is normal in $K_{m + 1}$ and by \eqref{action-in-A}, \eqref{action-in-x} and \eqref{action-in-y}  we have for $1 \leq i \leq m$ and $1 \leq j \leq m$
 \[ w_{m+1} x_i = s_i ^{-1} x_i w_{m+1}, \quad w_{m+1} y_i = r_i y_i w_{m+1} \quad \text{and} \quad w_{m+1} w_j = w_j w_{m+1}.\] Also \[w_{m+1} x_{m+1} = s_{m+1}^{-1} x_{m+1} w_{m+1} \quad \text{and} \quad w_{m+1} y_{m+1} = s_{m+1} y_{m+1} w_{m+1}.\]
Since $ \alpha(w_i) = r_{m+1} w_i$ therefore by Lemma of   \cite[Section 2.4]{dj}, $ w_i$ is normal in $K_{m+1}$ for $1\leq i \leq m$ with $$ w_i x_{m+1} = r_{m+1}^{-1}x_{m+1} w_i \quad \text{and} \quad w_i y_{m+1} = r_{m+1} y_{m+1} w_i .$$

This completes the inductive step and our claim is established.

\label{iteration of K_n}
\subsection{Skew commutator formulae for $K_n$}\label{skewformula} 
 The relation between $x_i$ and $y_i$ in the definition of $K_n$ can be rewritten as \[x_iy_i-s_iy_ix_i=w_{i-1},\ \ 1\leq i\leq n.\]
Adding $(s_i-r_i)y_ix_i$ to each side gives a simpler formula for $w_i$:
\[x_iy_i-r_iy_ix_i=w_i.\]
Set $[k]_{r_i,s_i}:= \frac{s_i^k - r_i^k}{s_i - r_i}$. 
Note that $[k]_{r_i,s_i}=0$ whenever $r_is_i^{-1}$ is a root of unity whose order divides $k$.
The following identities similar to those in \cite[Section 2.6]{dj} are easily checked using induction. 
\begin{itemize}
    
    \item [(i)] $x_i^ky_i=s_i^{k}y_i x_{i}^{k} + [k]_{r,s} w_{i-1} x_i^{k-1},\ \ 1\leq i\leq n$,
    \item[(ii)] $x_iy_i^k=s_i^{k}y_i^k x_{i} + [k]_{r,s} y_i^{k-1} w_{i-1},\ \  1\leq i\leq n$.
\end{itemize}
\begin{rema}
   It is important to mention that all the aforementioned results for $K_n$ are valid for any $r_i,s_i\in \mathbb{K}^*$.
\end{rema}
  \section{ The Localizations $\mathscr{B}_n$ and $\mathscr{C}_n$ } \label{localization-Kn}
   %namely, ${B_n^{\overline{q},\Lambda}}$ and  ${C_n^{\overline{q},\Lambda}}$  
   Certain important localizations of the \(n\)-th quantum multiparameter Weyl algebra \(A_n^{\overline{q},\Lambda}\) and Horton's multiparameter quantum algebra \(K_{n,\Gamma}^{P,Q}(\mathbb{K})\), both of which are iterated ambiskew polynomial rings, were discussed in \cite{dj} and \cite{asss}, respectively.
   For the algebra $K_n= K_{n,\Lambda}^{R,S,\lambda}(\mathbb{K})$ analogous localizations can be defined in a similar manner.
 In $K_n$,  let $\mathscr{Z}_0:=\{z_0^{j}\}_{j \geq 0}$, $\mathscr{W}_i:=\{w_i^{j}\}_{j \geq 0}$, $\mathscr{Y}_i:=\{y_i^{j}\}_{j \geq 0}$ and $\mathscr{X}_i:=\{x_i^{j}\}_{j \geq 0}$ for $1 \leq i \leq n$.  Since $z_0$ and each $w_i$ are normal elements, $\mathscr{Z}_{0}$, $\mathscr{W}_i$ are  Ore subsets in $K_n$. Clearly the product $\mathscr{W}=\mathscr{Z}_0 \mathscr{W}_1\cdots\mathscr{W}_n$ is also an Ore subset in  $K_n$. The localization of $K_n$ at $\mathscr{W}$ will be denoted by $\mathscr{B}_n$. By \cite[Lemma 1.3]{krg} and \cite[Lemma 1.4]{krg} (easily adapted to the present situation), the subsets $\mathscr{Y}_i$ and $\mathscr{X}_i$  for $i = 1, \cdots, n$ are  Ore subsets in  $K_n$.

 Given any sequence $v_1,\cdots,v_j$ with  $1 \leq j \leq n$ and each $v_i=y_i$ or $x_i$, there is a localization of $\mathscr{B}_n$ obtained by inverting $v_1,\cdots,v_j$. We call such a localization a $j$-fold localization of $\mathscr{B}_n$ and denote it by $\mathscr S_j$. It follows from \cite[Section 2.5]{dj} that $\mathscr{S}_n$ is generated as a $\mathbb{K}$-algebra by $\{z_0^{\pm 1},w_1^{\pm 1},\cdots,w_n^{\pm 1}, v_1^{\pm 1},\cdots,v_n^{\pm 1}\}$ and that the monomials $z_{0}^{c}w^{a_i}_iv^{b_j}_j$ (where $c,a_i,b_j\in \mathbb{Z}$) form a $\mathbb{K}$-basis for $\mathscr{S}_n$. In particular, the $n$-fold localization obtained by inverting $y_1,y_2,\cdots,y_n$ will be denoted as $\mathscr{C}_n$. Then $ \mathscr{C}_{n}$ is a quantum torus of rank $(2n+1)$ with generators $ z_0^{\pm 1},w_1^{\pm 1},\cdots, w_n^{\pm 1},y_1^{\pm1},\cdots, y_n^{\pm 1}$ and relations given in  \eqref{eq-zi} and \eqref{eq-yi} as studied by J.~C.~McConnell and J.~J.~Pettit in \cite{mp}. The matrix of multiparameters for $\mathscr{C}_n$ is as follows 
 \begin{equation}\label{the matrix for K_n}
     \Lambda({\mathscr{C}_n}):=\begin{pmatrix}
     1& 1 & 1& \cdots & 1 & r_1^{1/2} & r_2^{1/2} & \cdots & r_n^{1/2} \\
        1& 1 & 1 & \cdots & 1 & s_1 & r_2 & \cdots & r_n\\
         1&1 & 1 & \cdots & 1 & s_1 & s_2 & \cdots & r_n\\
         \vdots & \vdots & \cdots & \vdots & \vdots & \vdots & \cdots & \vdots\\
         1&1 & 1 & \cdots & 1 & s_1 & s_2 & \cdots & s_n\\
         r_1^{-1/2}&s_1^{-1} & s_1^{-1} & \cdots & s_{1}^{-1} & 1 & \lambda_{12} & \cdots & \lambda_{1n}\\
         r_2^{-1/2}&p_2^{-1} & s_2^{-1} & \cdots & s_{2}^{-1} & \lambda_{21} & 1 & \cdots & \lambda_{2n}\\
         \vdots & \vdots & \cdots & \vdots & \vdots & \vdots & \cdots & \vdots\\
         r_n^{-1/2}& r_n^{-1} & r_n^{-1} & \cdots & s_{n}^{-1} & \lambda_{n1} & \lambda_{n2} & \cdots & 1
     \end{pmatrix}.
 \end{equation}
 \begin{thm} \label{isom}
Let $\mathscr
{S}_n$ be an $n$-fold localization of $\mathscr{B}_n$ as defined above. Then the map $\theta:\mathscr{C}_n\rightarrow \mathscr{S}_n$ defined by for all $1\leq i\leq n$,
\[\theta(z_0)=z_0,\ \theta(w_i)=w_i,\ \theta(y_i)=\begin{cases} w_ix_i^{-1},& \text{when}\ v_i=x_i\\
y_i,&\text{when}\ v_i=y_i
\end{cases}\] is an isomorphism of $\mathbb{K}$-algebras.
\end{thm}
\begin{proof}
    This is a routine check noting        \eqref{eq-zi}, \eqref{eq-xi} and \eqref{eq-yi}. 
\end{proof}

\section{Modules over over a Quantum Torus}\label{Modules over over a Quantum Torus}

As seen in Section \ref{localization-Kn} ``a further localization'', namely, $\mathscr{C}_n$ of $K_n$, is a quantum torus. Recall that a quantum torus $\widehat{\mathcal{O}}_{\Lambda}(\mathbb{K}^{n})=\kk_{(\lambda_{ij})}[X_1^{\pm 1}, \cdots, X_n^{\pm 1}]$ of rank $n$ is defined to be the $\kk$-algebra generated by the variables $ X_1,\ldots,X_n$ together with their inverses subject to the relations:
$$ X_iX_j=\lambda_{ij}X_jX_i \qquad 1\leq i <j\leq n.$$
For  the quantum torus 
$\widehat{\mathcal{O}}_{\Lambda}(\mathbb{K}^{n})$ the $\lambda$-group (denoted $\Lambda$) 
is the subgroup of $\mathbb K^\ast$ generated by the multiparameters $\lambda_{ij}$.
The quantum tori are precisely the twisted group algebras $\mathbb K \ast A$ of a finitely generated free abelian group $A$ (written multiplicatively) over the field $\mathbb{K}$ (e.g., \cite{dp}). An algebra $\mathbb{K}\ast A$ is equipped with an injective map $a \mapsto \overline{a}$,~ for all $a \in A$ such that $\{\overline{a}: a \in A\}$ is a $\mathbb{K}$-basis. Thus $\alpha\in \mathbb{K} \ast  A$ has a unique expression $\alpha= \displaystyle\sum_{a \in A} \lambda_a \overline{a}$, where almost all $\lambda_a = 0$.  If $B \leq A$ then the subset of elements of the form  $ \displaystyle \sum_{b \in B} \lambda_b \overline{b}$ is a subalgebra that is itself a twisted group algebra of $B$ and is denoted as $ \mathbb{K} \ast B$.

It is known that for a subgroup $B \leq A$, the subset  $\mathbb{K} \ast  B \setminus \{0\}$ is an Ore subset in $\mathbb K \ast A$ (e.g., \cite{mp}).\par We recall that if $M $ is a module over a
 ring $R$ and $X$ is an Ore subset in $R$, one speaks of the $X$-torsion submodule of $M$. Here we shall be concerned with the case when $R = \mathbb{K} \ast A$ and $X = \mathbb{K} \ast B \setminus \{0\}$ for $B\leq A$. By a slight abuse of notation we will also refer to an $X$-torsion $\mathbb{K} \ast A$-module as $\mathbb{K} \ast B$-torsion and likewise speak of a $\mathbb{K} \ast B$-torsionfree module.
\par Next we briefly recall the definition of the GK dimension for $\mathbb{K}$-algebras and their modules.
Let $\mathcal A$ be an affine $\kk$-algebra  with a finite generating set $\{a_0, a_1, \cdots, a_m (=1)\}$. Set \[ \mathcal A_0 = \kk, \quad \mathcal A_1 = \sum_{i = 0}^m \kk a_i, \quad \mathcal A_i = (\mathcal A_1)^i\ (i \ge 2).\]
The sequence $\{\mathcal A_i\}_{i = 0}^\infty$ of finite-dimensional $\kk$-subspaces of $\mathcal A$ is known as the standard finite-dimensional filtration of $\mathcal A$ with respect to the given generating set.  Let $M$ be a finitely generated $\mathcal A$-module with a finite-dimensional generating subspace $M_0$.  Then $M$ has an associated finite dimensional filtration $\{ M_i \}_{i = 0}^\infty$, where $M_i = M_0\mathcal A_i$.
Then \[ \gkdim(A) := \limsup_{n \to \infty} \log_n \dim_{\kk}(\mathcal{A}_1^{n}) \]
and
\[ \gkdim(M_A) := \limsup_{n \to \infty} \log_n \dim_{\kk}(M_n). \]
 The interested reader is referred to \cite{kl} or \cite{mcr} for more details on the GK dimension.
In the articles \cite{mp} and \cite{cb} the following facts can be immediately deduced concerning the GK dimension of $\widehat{\mathcal{O}}_{\Lambda}(\mathbb{K}^{n})$-modules.
\begin{prop}\normalfont{([C. J. B. Brookes and J. R. J. Groves])}
\label{dimfgmod}
Let $M$ be a finitely generated module over $  \widehat{\mathcal{O}}_{\Lambda}(\mathbb{K}^{n})  $.  Then $\gkdim(M)$ equals to
\begin{itemize}
    \item[(i)] the maximal $d$ such that $M$ is not torsion as a module over the subalgebra $\mathfrak{C}_d$ generated by some subset $\{X_{i_1}^{\pm 1}, X_{i_2}^{\pm 1}, \cdots, X_{i_d}^{\pm 1}\}$ of $2d$ generators.
    \item[(ii)] $\sup \{\rk (C): C \leq A ~~ \text{and $M$ is not torsion over $\mathbb{K} \ast C$} \}$.
\end{itemize}
% together with their inverses.  
\end{prop}
\begin{proof}
This follows from \cite[Section 2]{cb}. 
\end{proof}
\begin{rema}\label{localization}
Let $M$ be a finitely-generated  $  \widehat{\mathcal{O}}_{\Lambda}(\mathbb{K}^{n})  $-module with GK-dimension $ d$  and  $\mathfrak{C}_d$ be  as in Proposition \ref{dimfgmod}. Thus $ \mathfrak{C}_d$ is a quantum torus of rank $d$. Since $\mathfrak{C}_d \setminus \{0\}$ is an Ore subset of  $  \widehat{\mathcal{O}}_{\Lambda}(\mathbb{K}^{n})  $, the $  \widehat{\mathcal{O}}_{\Lambda}(\mathbb{K}^{n})  $-module $M$ has a localization \[M\bigotimes_{ \widehat{\mathcal{O}}_{\Lambda}(\mathbb{K}^{n}) }\left( \widehat{\mathcal{O}}_{\Lambda}(\mathbb{K}^{n}) \bigotimes_{\mathfrak{C}_d} \mathfrak{D}_d\right)= M\bigotimes_{\mathfrak{C}_d} \mathfrak{D}_d\] that is a nonzero module over $ \widehat{\mathcal{O}}_{\Lambda}(\mathbb{K}^{n}) \bigotimes_{\mathfrak{C}_d} \mathfrak{D}_d$ and  a finite-dimensional $\mathfrak{D}_d$-vector space 
  (\cite[Section 2]{cb1}) where $\mathfrak{D}_d$ is the quotient division ring of the Noetherian domain $\mathfrak{C}_d$. Note that the algebra $ \widehat{\mathcal{O}}_{\Lambda}(\mathbb{K}^{n}) \bigotimes_{\mathfrak{C}_d} \mathfrak{D}_d$ is an iterated skew Laurent polynomial ring over $\mathfrak{D}_d$  that is generated by  the ``unlocalized generators''
 $X_t$ for all $t\in \{1,\cdots,n\}\setminus\{i_1,\cdots,i_d\}$ (together with their inverses).  
\end{rema}
\begin{prop} \cite[Theorem 3.9]{mp} \label{mp-result}
Suppose $N$ is a right module over the skew Laurent polynomial ring $ \widehat{\mathcal{O}}_{\Lambda}(\mathbb{K}^{n}) \bigotimes_{\mathfrak{C}_d} \mathfrak{D}_d$ with $\dim_{\mathfrak{D}_d}(N)=s<\infty$. Then for each $a,b\in \{1,\cdots,n\}\setminus\{i_1,\cdots,i_d\}$, the $s$-th power $\lambda_{ab}^{s}$ of $\lambda_{ab}$ lies in the subgroup of $\mathbb{K}^{*}$ generated by $\lambda_{ia},\lambda_{ib}$ and $\lambda_{ij}$ for all $i,j\in \{i_1,\cdots,i_d\}$.
\end{prop}
\begin{prop}\cite[Lemma 2.7]{cb}\label{cbgk}
  Suppose  a $ \mathcal{A}=   \widehat{\mathcal{O}}_{\Lambda}(\mathbb{K}^{n})  $-module $N$ is finitely-generated   over a subalgebra $\mathcal{B}$ generated by  a subset $\{X_{j_1}^{\pm 1},X_{j_2}^{\pm 1}, \ldots, X_{j_n}^{\pm 1}\}$ of the variables $\{X_1^{\pm 1},\ldots, X_n^{\pm 1}\}$  then  $\gkdim{N}_\mathcal{A}=\gkdim{N}_\mathcal{B}$.
\end{prop}

In the calculation of GK dimension the following result will be handy.
\begin{prop} \cite[Lemma 8.1.13]{mcr}\label{inequality-gk}
    Let $R$ be an affine $\mathbb{K}$-algebra and $M_R$ be finitely generated $R$-module.   If $R'$ is an affine subalgebra of $R$ and  $ M'$ a finitely generated $R'$-submodule of $M$ then $$\gkdim(M'_{R'}) \leq \gkdim(M_R).$$ 
\end{prop}

\begin{prop}
    $\gkdim(K_n)= 2n+1$.
\end{prop}
\begin{proof}
  As $K_n \subseteq \mathscr{C}_{n}$ by \emph{\cite[Lemma 8.1.13]{mcr}} it follows that $$ \gkdim(K_n) \leq \gkdim(\mathscr{C}_n)=2n+1.$$ On the other hand the subalgebra generated by $y_1,\ldots, y_n,z_0,w_1,\ldots, w_n$ is a quantum affine space  contained in $K_n$, whence $\gkdim(K_n) \geq 2n$. It follows that $\gkdim(K_n)=2n+1$.   
\end{proof}
\section{Bernstein-type inequalities}
In this section, we establish Bernstein-type inequalities for finitely generated modules over \(K_n\). Our approach relies on the computation of the Krull dimension of the 
quantum torus $\mathcal{C}_n$ arising as a further localization of $K_n$. 
To this end, a lower bound for the Gelfand--Kirillov dimension of 
finitely generated $K_n$-modules is is obtained in terms of the Krull dimension of the quantum torus $\dim(\mathcal{C}_n)$. %We first recall some results concerning quantum tori and their modules that will be used throughout this section.
It was shown in \cite{mp}  that the Krull and the global dimensions for a quantum torus $\mathcal{A}$ coincide and so we will write $\dim(\mathcal{A})$ to denote either of these.

As noted in  Section \ref{Modules over over a Quantum Torus} the rank $n$ quantum torus $\mathcal{A}:= \widehat{\mathcal{O}}_{\Lambda}(\mathbb{K}^{n}) $ has the structure of a twisted group algebra $\mathbb{K} \ast A$ of a free abelian group $A$ of rank $n$ over the field $\mathbb{K}$.  The subgroups $B \subseteq A$ so that the corresponding subalgebra $ \mathbb{K} \ast B$ is commutative plays an important role in the determination of $\dim(\mathscr{C}_n)$.   
   
    \begin{thm}\cite[Theorem A]{cb1}\label{bg-kdim}
        Let $ \mathcal{A}=\mathbb{K} \ast A$  be a quantum torus. Then $\dim(\mathbb{K} \ast A ) $ equals to 
        \begin{itemize}
            \item[(i)] $\sup \rk(B) $,
         where the supremum is taken over the subgroups $B \subseteq A$ for which the subalgebra $\mathbb{K} \ast B$ is commutative.
         \item[(ii)]  the cardinality of a maximal system of independent commuting monomials in $\mathcal{A}$.
        \end{itemize} 
    \end{thm}
    Recall the following result of C. J. B. Brookes concerning the Gelfand–Kirillov dimension of modules over quantum tori. 
\begin{thm}\emph{\cite[Theorem 2]{cb1}}\label{gk-krull}
    Let $M$ be a non-zero finitely generated module over a quantum torus $\mathcal{A}$ of rank $n$. Then $$ \gkdim(M) \geq n - \dim (\mathcal{A}).$$
\end{thm}
\begin{thm}\emph{\cite[Lemma 3.2]{asss}}\label{existanceholonomic}
    There exists a finitely generated module over a quantum torus $\mathcal{A}$ of rank $n$ with GK dimension  $n-\dim(\mathcal{A})$.
\end{thm}
\begin{lem}\label{kxy}
 Let $r_is_i^{-1}$ not be a root of unity for each $1 \leq i \leq n$. Then any nonzero simple $\mathscr{B}_n$-module $M$ is either $\mathscr{X}_i$-torsion-free or $\mathscr{Y}_i$-torsion-free for all $1\leq i\leq n$.
\end{lem}
\begin{proof}
  let $M$ be $\mathscr{X}_i$-torsion as well as $\mathscr{Y}_i$-torsion with $1\leq i\leq n$. Then we may pick $m(\neq 0)\in M$ such that $my_i=0$ and $mx_i^{k}=0$ but $mx_i^{k-1}\neq 0$ for some $k \ge 1$. Now using the skew-commutator formula (ii) in Section \ref{iteration of K_n}
\begin{align*}
    0=mx_i^{k}y_i&=m\big(s_i^{k}y_ix_i^{k}+[k]_{r,s}w_{i-1}x_{i}^{k-1}\big)\\
&= [k]_{r,s} r_i^{1-k} m x_i^{k-1}  w_{i-1}.
\end{align*}

As $s_i^k \neq r_i^k$  and $w_{i-1}$ is an invertible it follows that $mx_i^{k-1}= 0$ and  we have a contradiction.
\end{proof}
\begin{thm}\label{thmgk}
    Let $r_is_i^{-1}$ not be a root of unity for each $1 \leq i \leq n$ and  suppose that $\dim(\mathscr{C}_n)=d$. Let $M$ be a finitely generated $\mathscr{Z}$-torsionfree  $K_n$-module. Then \[ \gkdim (M)\geq 2n+1-d.\]
    Furthermore there always exists a finitely generated $\mathscr{W}$-torsionfree $K_n$-module with GK dimension $2n+1-d$.
\end{thm}
\begin{proof}
    Using Lemma~\ref{kxy} and Theorems~\ref{gk-krull} and
\ref{existanceholonomic}, together with the results on the
localizations of $K_n$ obtained in Section~\ref{localization-Kn},
the assertion follows by an argument analogous to that used
in the proof of \cite[Theorem~6.2]{asss}.
\end{proof}
In particular, the algebra  $\mathscr{C}_n$ can be viewed as a twisted group algebra $\mathbb{K} \ast A$ where $ A$ is the free abelian (multiplicative) group of rank $(2n+1)$ with $\mathbb{Z}$-basis $\{\widetilde{z}_0,\widetilde{w}_1\ldots, \widetilde{w}_n,\widetilde{y}_1,\ldots,\widetilde{y}_n\}$.  For an abelian group $A$ by the \emph{rank} of $A$ we mean its torsionfree rank, that is, \[ \rk(A): = \dim_{\mathbb Q}(A \otimes_{\mathbb  Z} \mathbb Q).\]
Note that $\mathscr{C}_n$ contains a copy %$\overline{A}$ 
of $ A$ under the correspondence \[\widetilde{z}_0^{r_0}\widetilde{w}_1^{r_1} \ldots \widetilde{w}_n^{r_n} \widetilde{y}_1^{s_1}\ldots \widetilde{y}_n^{s_n}\longmapsto \overline{\widetilde{z}_0^{r_0}\widetilde{w}_1^{r_1} \ldots \widetilde{w}_n^{r_n} \widetilde{y}_1^{s_1}\ldots \widetilde{y}_n^{s_n}}:= z_0^{r_0}w_1^{r_1} \ldots w_n^{r_n} y_1^{s_1}\ldots y_n^{s_n}.\] The monomials $\gamma z_0^{r_0}w_1^{r_1}\ldots w_n^{r_n} y_1^{s_1}\ldots y_n^{s_n}$ where $\gamma \in {\mathbb{K}}^{\ast}$ constitute  the group of trivial units of $ \mathbb{K} \ast  A$  and this group is nilpotent of class $2$ (\cite[Chapter 1]{dp}).  As a consequence, we have an alternating  bicharacter $\lambda: A \times A  \rightarrow \mathbb K^\ast$ defined by 
\begin{equation}\label{def_of_lambda}
    \lambda(a, a') = [ \overline{a}, \overline{a'}]\ \ \text{for}\ \   a, a'  \in A,
\end{equation} satisfying
\begin{equation}\label{lmbdadefn}
     \lambda(a,a'a'')=\lambda(a,a')\lambda(a,a'') \quad \text{and} \quad
     \lambda(a',a)={\lambda(a,a')}^{-1}.
\end{equation}

\subsection{The dimension of $\mathscr{C}_n$ when $s_i=1$}
In this subsection, we will study the case when $s_i=1$. In this case, the  relations matrix for $\mathscr{C}_n$ is as follows.
\begin{equation}\label{the matrix for K_n when s_i=1}
     \Lambda({\mathscr{C}_n}):=\begin{pmatrix}
     1& 1 & 1& \cdots & 1 & r_1^{1/2} & r_2^{1/2} & \cdots & r_n^{1/2} \\
        1& 1 & 1 & \cdots & 1 & 1 & r_2 & \cdots & r_n\\
         1&1 & 1 & \cdots & 1 & 1 & 1 & \cdots & r_n\\
         \vdots & \vdots & \cdots & \vdots & \vdots & \vdots & \cdots & \vdots\\
         1&1 & 1 & \cdots & 1 & 1 & 1 & \cdots & 1\\
         r_1^{-1/2}&s_1^{-1} & 1 & \cdots & 1 & 1 & \lambda_{12} & \cdots & \lambda_{1n}\\
         r_2^{-1/2}&p_2^{-1} & 1 & \cdots & 1 & \lambda_{21} & 1 & \cdots & \lambda_{2n}\\
         \vdots & \vdots & \cdots & \vdots & \vdots & \vdots & \cdots & \vdots\\
         r_n^{-1/2}& r_n^{-1} & r_n^{-1} & \cdots & 1 & \lambda_{n1} & \lambda_{n2} & \cdots & 1
     \end{pmatrix}.
 \end{equation}
\begin{lem}\label{kd-when-si=1}
Suppose that $s_i=1$ and that $r_i$ is not a root of unity for $1\leq i \leq n$. Then $\dim(\mathscr{C}_n)=n+1$.    
\end{lem}
\begin{proof}
We observe that $ w_0,w_1,\ldots,w_n$ are independent commuting monomials in $\mathscr{C}_n$. By Theorem \ref{bg-kdim} it follows that $\dim(\mathscr{C}_n) \geq n+1$.  Suppose  that $\dim(\mathscr{C}_n) \geq n+2$. Then by another application of Theorem \ref{bg-kdim} there exists a subgroup $B \leq A$ of rank $n+2$ such that $ \mathbb{K} \ast B$ is commutative, that is, $\lambda(b_1,b_2)=1$ for all $b_1,b_2\in B$. Let $W_{\overline{n}}$ and $Y$ be the subgroups of $A$  generated by $\{\widetilde{w}_0, \widetilde{w}_1,\ldots , \widetilde{w}_{n-1}\}$ and $\{\widetilde{y}_1 \widetilde{y}_2,\ldots , \widetilde{y}_n\}$ respectively. Now we define a map $\eta : W_{\overline{n}} \rightarrow \{0,1,\ldots,n-1\}$ by  $\eta(1)=0$ and for  $1 \neq \widetilde{w}_0^{k_0}\widetilde{w}_{1}^{k_1}\ldots \widetilde{w}_{i}^{k_i}\ldots\widetilde{w}_{n-1}^{k_{n-1}}$
    \[\eta(\widetilde{w}_0^{k_0}\widetilde{w}_{1}^{k_1}\ldots \widetilde{w}_{i}^{k_i}\ldots\widetilde{w}_{n-1}^{k_{n-1}})=\min\{i:k_i\neq 0\}.\]
     
\noindent \textsc{Step 1:} Since $\rk(W_{\overline{n}})= n$ it follows that $\rk( B \cap W_{\overline{n}}) \geq 1$. Let $$ i_1:= \min\{ \eta(\mu): 1 \neq \mu \in B \cap W_{\overline{n}}\}.$$ Note that $ 0 \leq i_1 \leq n-1$.  Pick $\mu_1 \in B  \cap 
  W_{\overline{n}} $ such that $\eta(\mu_1)= i_1$. Set $\mu_1=  \widetilde{w}_{i_1}^{x_{1,i_1}}\ldots \widetilde{w}_{n-1}^{x_{1,n-1}}$ ($x_{1,i_1}\neq 0$).  Let $B_1$ be a (virtual) complement of the subgroup $\langle\mu_1\rangle$ in $B$. Then $\rk(B_1)= n+1$. Let $ A_{i_1 +1,\overline{n}}$ be the subgroup of $A$ generated by $ W_{\overline{n}}$ and $\widetilde{y}_{i_1+1}$. Again as $\rk( A_{i_1+1,\overline{n}})= n+1$ thus $\rk(B_1 \cap A_{i_1+1,\overline{n}}) \geq 1$. Suppose that $1 \neq\gamma_1=\widetilde{w}_0^{p_{1,0}}\widetilde{w}_1^{p_{1,1}}\ldots \widetilde{w}_{n-1}^{p_{1,n-1}} \widetilde{y}_{i_1+1}^{s_{1,1}} \in B_1 \cap A_{i_{1}+1,\overline{n}} $. If $s_{1,1} \neq 0$ then in view of  \eqref{lmbdadefn}, \eqref{eq-zi} and \eqref{eq-yi}  the equality $\lambda\left(\mu_1,\gamma_1\right)=1$ means
\[1=\lambda(\widetilde{w}_{i_1}^{x_{1,i_1}}\ldots \widetilde{w}_{n-1}^{x_{1,n-1}},\widetilde{w}_0^{p_{1,0}}\widetilde{w}_1^{p_{1,1}}\ldots \widetilde{w}_n^{p_{1,n}} \widetilde{y}_{i_1+1}^{s_{1,1}})=\lambda( \widetilde{w}_{i_1}^{x_{1,i_1}},\widetilde{y}_{i_1+1}^{s_{1,1}})=r_{i_1+1}^{x_{1,i_1}s_{1,1}}\]
implies that $r_{i_1+1}$ is a root of unity, contrary to the hypothesis. Thus we can assume that $B_1 \cap A_{i_1+1,\overline{n}} \leq B\cap W_{\overline{n}}$.\\
\textsc{Step 2:} Let \[i_2:= \min\{ \eta(\mu): 1 \neq \mu \in B_1 \cap A_{i_1+1,\overline{n}}\}.\] Pick $\mu_2\in B_1\cap A_{i_1+1}$ such that $\eta(\mu_2)=i_2$. Set $\mu_2=  \widetilde{w}_{i_2}^{x_{2,i_2}} \ldots \widetilde{w}_{n-1}^{r_{2,n-1}}~(r_{2,i_2}\neq 0$). If $i_{2} < i_1$, by 
 a suitable relabeling we may assume that $i_1 < i_2$. On the other hand,  if $i_2= i_1$ then some combination $\mu_1^{j_1}\mu_2^{j_2}\in B\cap W_{\overline{n}}$ where $j_1,j_2 \in \mathbb{Z}$ satisfies $\eta(\mu_1^{j_1}\mu_2^{j_2})>i_1$  and replacing $\mu_2$ by $\mu_1^{j_1}\mu_2^{j_2}$ we may assume that $i_1 < i_2$.  
 \par Thus proceeding by induction,  there are commuting independent monomials $\mu_1,\cdots,\mu_k$ in $B\cap W_{\overline{n}}$ such that $i_1=\eta(\mu_1)<\cdots<\eta(\mu_k)=i_k$. Furthermore, let $\mu_j:=  \widetilde{w}_{i_j}^{x_{j,i_j}} \ldots \widetilde{w}_{n-1}^{x_{j,n-1}}$ ($1\leq j \leq k$, $x_{j,i_j}\neq 0$). We now pick a (virtual) complement $B_k$ of the subgroup  $\langle\mu_1,\mu_2,\ldots,\mu_k\rangle$ in $B$. Thus $\rk(B_k)= n+2-k$. Let $A_{i_1+1,i_2+1,\ldots ,i_k+1,\overline{n}}:=\langle W_{\overline{n}},\widetilde{y}_{i_1+1},\ldots, \widetilde{y}_{i_k+1}\rangle$. Since $\rk(A_{i_1+1,i_2+1,\ldots ,i_k+1,\overline{n}})=n+k$, we have $\rk(B_k\cap A_{i_1+1,i_2+1,\ldots ,i_k+1,\overline{n}})\geq 1$. Suppose $ 1\neq\gamma_k=\widetilde{w}_0^{p_{k,0}}\widetilde{w}_1^{p_{k,1}}\ldots \widetilde{w}_{n-1}^{p_{k,{n-1}}} \widetilde{y}_{i_1+1}^{s_{k,1}}\widetilde{y}_{i_2+1}^{s_{k,2}}\ldots \widetilde{y}_{i_k+1}^{s_{k,k}} \in B_k \cap A_{i_1+1,i_2+1,\ldots,i_k+1,\overline{n}}$. Let 
 $$t:=\max\{u: 1\leq u\leq k~\text{and}~ s_{k,u}\neq 0 \}.$$
 
 Then the equality  $\lambda(\mu_t,\gamma_k)=1$ means
 \begin{align*}
   1= \lambda(\mu_{t},\gamma_k) &=  \lambda( \widetilde{w}_{i_t}^{r_{t,i_t}}\ldots \widetilde{w}_{n-1}^{r_{t,n-1}}  ,\widetilde{w}_1^{p_{k,0}}\widetilde{w}_1^{p_{k,1}}\ldots \widetilde{w}_{n-1}^{p_{k,{n-1}}} \widetilde{y}_{i_1+1}^{s_{k,1}}\widetilde{y}_{i_2+1}^{s_{k,2}}\ldots \widetilde{y}_{i_t+1}^{s_{k,t}})\\ &=  %\lambda(\widetilde{z}_{i_t}^{r_{t,i_t}},\widetilde{y}_{i_t}^{s_{k,t}}\ldots \widetilde{y}_{i_k}^{s_{k,k}})\\=&
\lambda(\widetilde{w}_{i_t}^{r_{t,i_t}},\widetilde{y}_{i_t+1}^{s_{k,t}})\\
   &=    r_{i_t+1}^{{r_{t,i_t}}{s_{k,t}}},
 \end{align*}
contrary to  the hypothesis that $r_{i_t+1}$  is  not a root of unity. It follows that  $B_k \cap A_{i_1+1,i_2+1,\ldots,i_k+1,\overline{n}} \leq B\cap W_{\overline{n}}$. Let 
\[i_{k+1}:= \min\{ \eta(\mu):1\neq \mu \in B_k \cap A_{i_1+1,\ldots,i_k+1,\overline{n}}\}.\] 
Pick $\mu_{k+1}\in B_k\cap A_{i_1+1,\ldots,i_k+1,\overline{n}}$ such that $\eta(\mu_{k+1})=i_{k+1}$. If $i_{k+1} \notin \{i_1, \ldots, i_k\}$ then  by 
 a suitable relabeling we may assume that  
 \begin{equation}\label{x2}
   i_1 = \eta(\mu_1) < \ldots < i_k=\eta(\mu_k) < i_{k+1}= \eta(\mu_{k+1}).
   \end{equation}
   Otherwise, if $i_{k+1} \in \{i_1, \ldots, i_k\}$,  
 then it is clear that taking suitable combinations of the  $\mu_j$ as in Step 2 we may obtain \eqref{x2} after a relabeling of indices, if necessary.

    \par  Finally we obtain commuting independent monomials $\mu_0,\mu_1,\cdots,\mu_{n-1}$ in $B\cap W_{\overline{n}}$ such that $i_0=\eta(\mu_0)<\cdots<i_{n-1}=\eta(\mu_{n-1})$. It follows that  the the subgroup $S:=\langle \mu_1,\cdots,\mu_{n-1} \rangle$  of $B \cap W_{\overline{n}}$ satisfies $m:=[W_{\overline{n}}:S]< \infty$. Thus $\widetilde{w}_i^m \in S$ for all $i\in\{1, \ldots , n-1\}$. 
    \par Now as $\rk(Y)=n$, we have $\rk(B\cap Y)\geq 1$. Suppose that $1 \neq \gamma=\widetilde{y}_1^{x_1}\cdots \widetilde{y}_i^{x_i}\cdots \widetilde{y}_n^{x_n}$ in $B\cap Y$.
    Let 
 $$t:=\max\{i: 1\leq i\leq n~\text{and}~ x_{i}\neq 0 \}.$$
    %Let $t$ denote the minimum subscript $i$ in the presentation of $\gamma$ such that $r_i\neq 0$.
    Then the equality $\lambda(\widetilde{w}_{t-1}^{m},\gamma)=1$  means 
    \begin{align*}
        1=\lambda(\widetilde{w}_{t-1}^{m}, \widetilde{y}_1^{x_2}\cdots  \widetilde{y}_t^{x_t})=r_t^{mx_t}      
    \end{align*}
    implies that $r_t$ is a root of unity,  contrary to the hypothesis. This contradiction reveals that $\dim(\mathscr{C}_n)= n+1$.
\end{proof}
\begin{theorem_C}\label{coro-for-pi1}
   Suppose that $s_i=1$ and no $r_i$ is a root of unity   $1\leq i \leq n-1$. Let $M$ be a nonzero finitely generated module over $K_n$ that is not a $\mathscr{W}$-torsion module, then \[ \gkdim (M) \geq n = \frac{\gkdim(K_n) -1}{2} .\]  
\end{theorem_C}
\begin{proof}
    The assertion follows immediately from Lemma~\ref{kd-when-si=1} and Theorem~\ref{thmgk}.
\end{proof}
\subsection{A simpler proof of the Bernstein inequality for quantum Euclidean Space.}\label{quickproveeuclid}
In this subsection, we consider the case of the Quantum Euclidean Space $\mathcal{O}_q(\mathfrak{o}\mathbb{K}^{2n+1})$, that is, when $r_i=q^{-2}$, $s_i=1$, $\lambda_{ij}=q^{-1}$ for $i<j$. Although the Bernstein-type inequalities for theis algebra follows from the Theorem~BI, shorter proof is presented here. In this case, the  relations matrix for $\mathscr{C}_n$ is as follows.
\begin{equation}\label{the matrix for K_n when s_i=1,euclid}
     \Lambda({\mathscr{C}_n}):=\begin{pmatrix}
1 & 1 & 1 & \cdots & 1 & q^{-1} & q^{-1} & \cdots & q^{-1}\\
1 & 1 & 1 & \cdots & 1 & 1 & q^{-2} & \cdots & q^{-2}\\
1 & 1 & 1 & \cdots & 1 & 1 & 1 & \cdots & q^{-2}\\
\vdots & \vdots & \vdots & \ddots & \vdots & \vdots & \vdots & \ddots & \vdots\\
1 & 1 & 1 & \cdots & 1 & 1 & 1 & \cdots & 1\\
q & 1 & 1 & \cdots & 1 & 1 & q^{-1} & \cdots & q^{-1}\\
q & q^2 & 1 & \cdots & 1 & q & 1 & \cdots & q^{-1}\\
\vdots & \vdots & \vdots & \ddots & \vdots & \vdots & \vdots & \ddots & \vdots\\
q & q^2 & q^2 & \cdots & 1 & q & q & \cdots & 1
\end{pmatrix}.
 \end{equation}
 \begin{lem}\label{kdim euclidean}
Suppose that  $q$ is not a root of unity. Then the Krull dimension of $C_n$ associated with $\mathcal{O}_q(\mathfrak{o}\mathbb{K}^{2n+1})$ is $n+1$.
\end{lem}
\begin{proof}
Here, \(\rk(\Lambda)=1\), and moreover, \(\Lambda=\langle q\rangle\).In view of \eqref{def_of_lambda}, we have
\[\lambda(a, a') = [ \overline{a}, \overline{a'}]=q^{H(a,a')}\ \ \text{for}\ \   a, a'  \in A.\]
Since $\lambda$ is an alternating bicharacter, the map $H \colon A \times A \to \mathbb{Z}$ is a skew-symmetric form on the $\mathbb{Z}$-module $A$. Therefore, with respect to the basis $\{\widetilde{z}_0,\widetilde{w}_1\ldots, \widetilde{w}_n,\widetilde{y}_1,\ldots,\widetilde{y}_n\}$ the matrix of $H$ is given by 
\begin{equation}
H=
\begin{pmatrix} 0&0&0&\cdots&0&-1&-1&\cdots&-1\\\ 0&0&0&\cdots&0&0&-2&\cdots&-2\\\ 0&0&0&\cdots&0&0&0&\cdots&-2\\\ \vdots&\vdots&\vdots&\ddots&\vdots&\vdots&\vdots&\ddots&\vdots\\\ 0&0&0&\cdots&0&0&0&\cdots&0\\\ 1&0&0&\cdots&0&0&-1&\cdots&-1\\\ 1&2&0&\cdots&0&1&0&\cdots&-1\\\ \vdots&\vdots&\vdots&\ddots&\vdots&\vdots&\vdots&\ddots&\vdots\\\ 1&2&2&\cdots&0&1&1&\cdots&0 \end{pmatrix}_{(2n+1)\times (2n+1)}. 
\end{equation}
By Theorem~\ref{bg-kdim}, $\dim(\mathscr{C}_n)$ equals the maximum rank of an isotropic $\mathbb{Z}$-submodule of $A$ for the bilinear form $H$.We have already seen that $\dim(\mathscr{C}_n) \geq n+1$ as $ z_0,w_1,\ldots,w_n$ are independent commuting monomials in $\mathscr{C}_n$. Now we claim that $\dim(\mathscr{C}_n) =n+1$. Indeed, suppose that $\dim(\mathscr{C}_n) >n+1$. Then there exists a $\mathbb{Z}$-submodule $B \leq A$ of rank at least $n+2$ such that $B$ is istropic submodule for $H$.  Without loss of generality, we may assume that $\ker(H) \subseteq B$. One readily observes that $\rk(\ker(H)) = 1$. Moreover,   we may regard $H$ as a form on the $\mathbb Q$-space $V: =  A\otimes_{\mathbb Z} \mathbb Q$. Set $\ker_V(H) := \ker(H) \otimes_\mathbb{Z} \mathbb{Q}$ and $B_{V} = B  \otimes_{\mathbb Z} \mathbb Q$. Now $H$ induces a non-degenerate alternating form on the quotient space $V/\ker_{V}(H)$. Consequently, since $\dim_{\mathbb{K}}(V/\ker_{V}(H)) = 2n$, the dimension of any isotropic subspace of $V/\ker_{V}(H)$ with respect to $H$ is at most $n$. On the other hand $B_{V}/\ker_{V}(H)$ is an isotropic subspace of $V/\ker_{V}(H)$ with respect to $H$. However,
$\dim(B_{V}/\ker_{V}(H)) \geq n+1$, which leads to a contradiction.
\end{proof}
\begin{theorem_Y}
       Suppose that $ q $ is not a root of unity. Let $M$ be a nonzero finitely generated module over $\mathcal{O}_q(\mathfrak{o}\mathbb{K}^{2n+1})$ that is not a $\mathscr{W}$-torsion module, then \[ \gkdim (M) \geq n = \frac{\gkdim(\mathcal{O}_q(\mathfrak{o}\mathbb{K}^{2n+1})) -1}{2} .\] 
\end{theorem_Y}
\begin{proof}
    The result follows by combining Lemma~\ref{kdim euclidean} with Theorem~\ref{thmgk}.
\end{proof}
\begin{rema}
 Theorem-BI and Corollary-BI can fail without the `not $\mathscr{W}$-torsion' assumption on $M$. In fact, for each $0 \leq i < n+1$  there exists a finitely generated $\mathscr{W}$-torsion $K_n$-module $M$ with $\gkdim M=i$. Such modules can be constructed by following a similar construction to that in \cite[Remark 3.3]{nf} and \cite[Remark~6.2]{asss}.
 \end{rema}
\section{Non-holonomic simple $K_1$-modules}\label{nonholonomicsection}
Recall that the algebra $K_1$ (see Section~\ref{introduction}) generated by  $z_0, x_1, y_1$  satisfying the relations:
\begin{equation*}z_0 y_1 = r_1^{1/2} y_1 z_0, \quad z_0 x_1 = r_1^{-1/2} x_1 z_0, \quad x_1 y_1 - s_1 y_1 x_1 = \lambda z_0^2.\end{equation*}
{Throughout this section, we assume  that  $r_1^{1/2}$ and $s_1$ are multiplicatively independent.} Then in this case  $C_1$ is generated by $z_0^{\pm1},w_1^{\pm 1}$ and $w_2^{\pm 1}$ satisfying the relations
\begin{equation*}z_0 w_1 =  w_1 z_0, \quad z_0 y_1 = r_1^{1/2} y_1 z_0, \quad w_1 y_1 = s_1 y_1 w_1.\end{equation*}
Since $z_0,w_1$ are commuting independent monomials, we obtain, together with the assumptions on the parameters $r_1$ and $s_1$, that \(\dim(C_1)=2\). Thus  in view of Theorem \ref{thmgk}  any finitely generated $\mathscr{Z}$-torsionfree  $K_1$-module $M$, \[ \gkdim (M)\geq 1.\]
 Let $f$ be as in \eqref{definf}. Our strategy towards proving the main Theorem QNH-1  is as follows.
\begin{itemize}
    \item[ Step 1:]  We will construct a simple $C_1$- module $ M_C(f)$ with  GK dimension $2$. In fact, $ M_C(f)$ will be of the form $ C_1 / I$ for a suitable 
 right maximal ideal $I$ of $ C_2$. 
 \end{itemize}
 \begin{rema}
    Non-holonomic simple modules over a quantum torus $\widehat{\mathcal{O}}_{\Lambda}(\mathbb{K}^{n})$ of rank $n$ with centre \(\mathbb K\) have previously been constructed in \cite{ag} under certain assumptions. The construction in Step 1 follows a somewhat similar approach with suitable modifications.
 \end{rema}
 \begin{itemize}
    \item[ Step 2:]  $ J := B_1  \cap I $ is a right maximal ideal in $ B_1$. We thus obtain a simple $B_1$-module  $M_B(f):=B_1 /J$ and it will be seen that $$\gkdim(M_B(f)) = \gkdim(M_C(f))=2.$$ 
    \item [ Step 3:] $ J_1 := J \cap K_1$ is a right maximal ideal in $ K_1$. Thus $ M_K(f) := K_1 / J_1$ is a simple $ K_1$-module and as we will show  $$\gkdim(M_K(f))  = 2.$$
\end{itemize}

 Before we can construct the simple module $ M_C(f)$ we introduce a ``still further'' localization $ D_1= C_1 T^{-1} $  where $ T = Q \setminus \ \{ 0\} $ and $ Q$ is the subalgebra of $C_1$  generated by $ z_0^{\pm 1},w_1^{\pm 1}$. Thus $ C_1= Q[y_1^{\pm 1};\sigma] $ where $\sigma\in \aut_{\mathbb{K}}Q$  is defined by    $$ \sigma(z_0) = r_1^{-1/2} z_0 \quad \text{and} \quad \sigma(w_1) = s_1^{-1} w_1.$$   Also it can be observed that  $ D_1= D[y_1^{\pm 1}; \overline{\sigma}] $ is a skew-Laurent polynomial ring over $D$ where $ D$ is the  skew-field  of the noetherian-domain $ Q$ and $ \overline{\sigma}\in \aut_{\mathbb{K}}D$ is the extension of $\sigma$ to $D$. 
 \par  Observe that $D_1=D[y_1^{\pm 1},\overline{\sigma}]$ is a principal right ideal domain.  Since $f$ is irreducible in $D_1$ thus $f$ generates the right maximal ideal, say $\mathfrak{m}$ in $D_1$. 
\begin{defin} \label{unitary}
Suppose that  $\alpha =  \displaystyle\sum_{i = r}^s \beta_i y_1^i \in C_1 $ where $ \beta_i \in Q$ and $r,s\in \mathbb{Z}$ with $r\leq s$ and $\beta_r, \beta_s \ne 0$. Then $\alpha$ is called \emph{unitary} with respect to $Q$ if and only if $\beta_r$ and $\beta_s$ are units in $Q$.
\end{defin}
\begin{prop} \label{unitary_and_fg}
In the Definition \ref{unitary} an element $\alpha \in C_1$ is unitary with respect to $Q$ if and only if $C_1/\alpha C_1$ is a finitely generated $ Q$-module.  
\end{prop}
\begin{proof}
   This can be easily checked (see \cite[Proposition 2.1]{arta})
\end{proof}
\begin{prop}\label{fg}
   $ C_1 / C_1 \cap \mathfrak{m}$ is a finitely generated $Q$-module where $ \mathfrak{m}= fD_1$. Moreover, $ C_1 \cap \mathfrak{m}=f C_1$.   
\end{prop}
\begin{proof}
    In view of Proposition \ref{unitary_and_fg} the quotient $C_1/fC_1$ is finitely generated $Q$-module.  Moreover, since  $fC_1 $ is a $Q$-submodule of  $C_1 \cap \mathfrak{m}$ and we have the canonical isomorphism $$  C_1 / C_1 \cap \mathfrak{m} \cong \frac {C_1/fC_1}{(C_1 \cap \mathfrak{m}) /fC_1}$$ it follows that $ C_1 / C_1 \cap \mathfrak{m}$ is also finitely generated as a $Q$-module.\par
    For the second part, it suffices to show that $ C_1\cap \mathfrak{m} \subseteq fC_1$. Let $g \in  C_1\cap \mathfrak{m} $.  Since $ g \in C_1$,  $g$ can be expressed of the form:
\begin{equation}\label{repginc_1}
 g= \sum_{k=r}^s c_k(z_0,w_1) y_1^k   
\end{equation}
for some integers $r \le s$ and  $c_k(z_0, w_1) \in Q$ with $c_r(z_0, w_1), c_s(z_0, w_1) \neq 0$. On the other hand $g \in \mathfrak{m}$ implies $g = f h$ for some $h \in D_1$. Let 
\[h:=\sum_{k=r_{1}}^{s_1} d_k(z_0,w_1) y_1^k\]
    for some integers $r \le s$ and  $d_k(z_0, w_1) \in D$ with ${d_{r_{1}}}(z_0, w_1), {d_{s_{1}}}(z_0, w_1) \neq 0$. Thus,
    \begin{equation}\label{repgind_1}
  \begin{aligned}
    g &= (z_0w_1y_1+1)\sum_{k=r_1}^{s_1} d_k(z_0,w_1) y_1^k \\
      &= \sum_{k=r_1}^{s_1} z_0w_1 \overline{\sigma}^{-1}(d_k(z_0,w_1))y_1^{k+1} + \sum_{k=r_1}^{s_1} d_k(z_0,w_1) y_1^k.
  \end{aligned}
\end{equation}
 Now $C_1 \subseteq D_1$ forces  $ s=s_1+1$ and $ r = r_1$. We claim that $d_k(z_0,w_1) \in Q$ for all $k \in \{r_1, \dots, s_1\}$ To establish this, we proceed by induction on $k$ that $d_k(z_0,w_1) \in Q$ for all $k \in \{r_1, \dots, s_1\}$. For the base case $k=r$: equating the coefficient of $y_1^{r_1}$ in \eqref{repginc_1} and  \eqref{repgind_1}  gives
$d_r(z_0,w_1)=c_r(z_0,w_1) \in Q$. Suppose $d_{k-1}(z_0,w_1) \in Q$ for some $k \in \{r_1+1, \dots, s_1\}$. Since  $ \overline\sigma^{-1}(Q)=\sigma^{-1}(Q)=Q$, so $\sigma^{-1}(d_{k-1}(z_0,w_1)) \in Q$. Furthermore, $z_0w_1 \in Q$, so $z_0w_1\sigma^{-1}(d_{k-1}(z_0,w_1)) \in Q$. Since $c_{k}(z_0,w_1) \in Q$, it follows that $$d_{k}(z_0,w_1) = c_{k}(z_0,w_1) - z_0w_1\sigma^{-1}(d_{k-1}(z_0,w_1)) \in Q .$$ By induction, every coefficient $d_{k}(z_0,w_1)$ lies in $Q$ for all $r_1 \le k \le s_1$. Consequently, $ h \in C_1$ implies that $g\in f C_1$.
\end{proof}
The following result is fundamental in carrying out the above plan.
\begin{lem}\cite[Lemma 3.4]{bav}\label{bav}
Let $ A$ be a ring and $ B = AS^{-1}$  be the right Ore-localization of the ring $A$ at an Ore subset $S$ of $A$. Let $\mathfrak{m}$ be a maximal right ideal of $ B$ then the $ A$-module  $ A/(A \cap\mathfrak{m})$ is simple if and only if the $\hm_A( A/A\cap \mathfrak{m}, N) =0$ for all simple $S$-torsion $ A$-modules $ N$.
\end{lem}
%\begin{proposition}
%Let $A = B \times \langle a \rangle$ and $I$ be a right ideal in  $F \ast A$. Then
%$(F \ast A)/I$ is finitely generated as $F \ast B$-module if and only if $I$ contains an element $\alpha$ that is unitary  with respect to  $F \ast B$.  
%\end{proposition}

%$M$ is a $Q_{n,0} \setminus \{0\}$-torsionfree simple $B_n$-module. Then from the proof of the Theorem \ref{gkl}, we can conclude that $M\mathcal{V}^{-1}$ must be $Q_{n,n-1}$-torsionfree simple $S_n$-module. Let $D$ denote the quotient division ring of $Q_{n,n-1}$. Therefore $M\mathcal{V}^{-1}$ becomes a simple module over $D[v_{i_n}^{\pm 1},\sigma]$. Observe that $D[v_{i_n}^{\pm 1},\sigma]$ is a principal left ideal domain, and hence any maximal ideal is generated by some irreducible polynomial.

\begin{lem}\label{notor}
There exists no nonzero $C_1$-module which is finitely generated and torsion over the quantum torus $Q$.
\end{lem}
\begin{proof}
Suppose $N$ is such a nonzero $C_1$-module. Then in view of Proposition \ref{cbgk}, $\gkdim (N_{C_1})=\gkdim (N_{Q})$. By Proposition \ref{dimfgmod}  it follows that $\gkdim (N_{Q})< 2$. Thus  $\gkdim (N_{Q})=1$. Then in view of Proposition \ref{dimfgmod},  This is maximal such that $N$ is not torsion as a module over the subalgebra $\mathfrak{C}_1$ of $Q$ generated by either $z_{0}^{\pm 1}$ or $w_{1}^{\pm 1}$.  Thus it is evident from Remark \ref{localization}  that  \[N \bigotimes_{\mathfrak{C}_1} \mathfrak{D}_1\] is a nonzero module over $C_1\bigotimes_{\mathfrak{C}_1} \mathfrak{D}_1$ and a finite-dimensional  $\mathfrak{D}_1$-vector space (say, $p$). Thus  there is at least one ``unlocalized  generator'' among $z_0$ and $w_1$, besides  $y_1$. Therefore in either case  in view of Proposition \ref{mp-result}  either $r_1^{p/2} \in \langle s_1\rangle $ or $s_1^{p} \in \langle r_1^{1/2}\rangle $, which contradicts the hypothesis.
\end{proof}
 
%Suppose $\mathfrak{m}$ be a maximal left ideal in $D[y_1^{\pm 1},\sigma]$ such that $S_n/{S_n\cap\mathfrak{m}}$ is finitely generated over $Q_{n,n-1}$. %Such a maximal left ideal exists in $D[y_1^{\pm 1},\sigma]$, for example, take the maximal left ideal generated by the fundamental element $v_{i_n}+1$.
%\begin{rema}
 %  We can observe that the right ideal $ C_n \cap \mathfrak{m}= fC_n$. At first it is easy to check that $ fC_n \leq  C_n \cap \mathfrak{m} $. Now as $ Q$ is noetherian and  by Proposition \ref{fg}, $C_n /{f C_n}$ is finitely generated then $ C_n \cap \mathfrak{m}/ fC_n$ is also finitely generated. Now  $ C_n \cap \mathfrak{m}/ fC_n$ is torsion over $Q$ then  
%\end{rema}
\begin{lem}\label{sim1}
The module $ M_C(f)=C_1/{C_1\cap\mathfrak{m}}$ is simple $C_1$-module with GK-dimension $2$ where $\mathfrak{m}=fD_1$.
\end{lem}
\begin{proof}
At first, we will show that  $M_C(f)$ is a simple module.  In view of Lemma \ref{bav} it suffices to show that $\hm_{C_1}(M_C(f),N)=0$ for all $Q$-torsion simple $C_1$-modules $N$. If possible let $0\neq \phi\in \hm_{C_1}(M_C(f),N)$. Then $\phi$ is surjective and hence $N$ becomes a finitely generated $Q$-module by Proposition \ref{fg}.  Thus in view of % it is easy to see that the $C_n$-module $C_n/{C_n\cap\mathfrak{m}}$ is a finitely generated over $Q$. 
 Lemma \ref{notor} we obtain $N=0$, a contradiction. Again clearly the module $M_C(f)$ is torsionfree over $Q$, % where  $ T = Q \setminus \{0\}$ 
 so in view of Proposition \ref{dimfgmod} $$\gkdim ((M_C(f))) \geq 2.$$ Also it follows from \cite[Proposition 3.15]{kl} $$\gkdim ((M_C(f)) \leq 2.$$
\end{proof}
 By Lemma \ref{sim1}, $C_1\cap \mathfrak{m}$ is a maximal right ideal of $C_1$. Denote $I:=C_1\cap \mathfrak{m}$.  This completes Step 1.
 \begin{rema}
     In view of Lemma~\ref{sim1} and Proposition~\ref{fg}, the module $ M_C(f)=C_1/{I}$ is a non-holonomic simple $C_1$-module with GK-dimension $2$, where $I= fC_1$.
 \end{rema}

%\begin{rema}
% The lower bound for the GK dimension of a nonzero finitely generated $K_n$-module in Corollary \ref{bi-for-k} depends on the dimension of its localization $\mathscr{C}_n$. The dimension of $\mathscr{C}_n$ with the hypothesis as in Theorems BI-1 and BI-2 is computed in Theorems \ref{kd-when-pi=1} and \ref{kd-when-qi=1} respectively.
%\end{rema}

 %and the localizations $\mathscr B_n$, $
%\mathscr S_n$ and \C_n exist. \cite{dj}.  Consequently  a simple $A_n$-module may be embeded in a simple $S_n$-module and as shown in $S_n \cong C_n$ has dimension $n$ (Theorem \ref{kd-when-pi=1}). Then as 
% Although $A^{\overline{q},\Lambda}_{n}$ does not fall in the class of algebras 
% By  Corollary \ref{krull-for-weyl} we have $ \dim(C_n)=n$. Now remainder of the proof follows a similar approach to that of Lemma \ref{lemmm} and Corollary \ref{bi-for-k}  
%Note that the element $f \in  I$.

 Recall that $C_1$ is a localization  of $B_1$ (Section \ref{localization-Kn}) at the Ore subset $\mathcal{Y}=  \{y_1^{j}: j \in \mathbb{N}_{0}\}$. Let  $$ J:= B_1 \cap I=  B_1 \cap \mathfrak{m}. $$
\begin{lem}\label{sim3}
For all simple $\mathcal{Y}$-torsion $B_1$-modules $N$, the $\hm_{B_{1}}(B_{1}/J,N)=0$. 
\end{lem}
\begin{proof}
 %Note that the irreducible element $f$ is in $J$.
Suppose $0\neq \phi\in \hm_{B_{1}}(B_{1}/J,N)$. Then by the simplicity of $N$ the homomorphism $\phi$ is surjective and hence $N\cong B_1/J'$ for some right ideal $J'\supset J$. As $N$ is $\mathcal{Y}$-torsion, hence we can choose a minimal element $k\in \mathbb{N}$  such that the element $y_1^{k} \in J'$. 
 We now claim that $k=0$. Indeed let $k>0$. As  $f\in J$,  \begin{equation}\label{eq2}
    (z_0 w_1 y_1+1)y_1^{k-1}\in J\subset J',
\end{equation} 
     it follows that  $y_1^{k-1}$, which contradicts the minimality of $k \in \mathbb{N}_{ 0}$.  Hence we conclude that $1\in J'$ so that $N=0$.
\end{proof}
Combining the preceding lemma with Lemma~\ref{bav},
we obtain the first assertion of the following theorem.
\begin{theorem_B}\label{nonholo1}
Let $r_1, s_1 \in \mathbb{K}^*$ such that  $r_1^{1/2}$ and $s_1$ are multiplicatively independent. Then the $B_1$-module $M_{B}(f)$ is simple and has GK-dimension $2$.
\end{theorem_B}  
It remains only to prove the second assertion. Note that 
\begin{equation}\label{2nd-somorphism}
 M_B(f)= B_1 /J = B_1/{I \cap B_1} \cong {(B_1 + I)} / I \subseteq C_1 / I= M_C(f).  
\end{equation}
By \eqref{2nd-somorphism}, $M_B(f)$ is a $B_1$-submodule  of $ M_C(f)$ and (by construction) the latter is torsionfree as $ Q$-module. Let $ Q'$ be the subalgebra of $B_1$ generated by  $z_0,w_1$. Then $Q'$ is a quantum affine space of rank $2$ contained in $Q$ and consequently  $M_B(f)$ is torsionfree as $Q'$-module.
  Since $M_B(f)$ is a simple $B_1$-module, $M_B(f)=m_0B_1$ for some  nonzero $m_0  \in M_B(f)$. Suppose $M'$ is a $Q'$-submodule of $M_B(f)$ generated by $m_0$. Since $Q'$ is a subalgebra of $B_n$ and $ M'  \cong Q'$ as $ Q'$-module therefore   in view of Proposition \ref{inequality-gk} we have  \[2= \gkdim(Q'_{Q'})=\gkdim(M'_{Q'})\leq \gkdim ((M_B(f))_{B_1}) .\]
Again by Lemmas \ref{inequality-gk} and \ref{sim1} we have \[\gkdim ((M_B(f))_{B_1})\leq \gkdim ((M_C(f))_{C_1}) =2.\] 
    %Also, observe that the quantum affine space $Q'$ associated with $Q$ is a subalgebra of $B_n$. 
    This completes the proof.

By Theorem~QNH-1, $J$ is the desired maximal right ideal of $B_1$. This completes Step 2.   Recall that $B_1$ is a localization  of $K_1$ (Section \ref{localization-Kn}) at the Ore subset $\mathscr{W}=  \{z_0^{j_0},  w_1^{j_1}: j_0,j_1 \in \mathbb{N}_{0}\}$. Denote $J_1:=K_1\cap J$.
\begin{lem}\label{sim4}
For all simple $\mathscr{W}$-torsion $K_1$-modules $N$, the  $\hm_{K_{n}}(K_{1}/J_1,N)=0$.
\end{lem}
\begin{proof}
    Let $0\neq  \hm_{K_{1}}(K_{1}/J_1,N)$. Then  the simplicity of $N$ implies $N\cong K_1/J_1'$ for some right ideal $J_1'\supset J_1$. As $N$ is $\mathcal{W}$-torsion, hence we can choose a minimal element $(k_0,k_1)\in \mathbb{N}^2_{0}$ under the lexicographic order on $\mathbb{N}^2_{ 0}$ such that the element $z_0^{k_0}w_1^{k_1} \in J'$. 
 We now claim that $k_0=k_1=0$. Without loss of generality
suppose that $k_0>0$.  Thus  \begin{equation}\label{eq02}
    (z_0w_1y_1+1)z_0^{k_0-1}w_1^{k_1}\in J_1\subset J_1'.
\end{equation} 
Since the $y_1 $  quasi-commute with $z_0,w_1$   it follows that 

  \[ z_0^{k_0-1}w_1^{k_1}\in J_1',\] which contradicts the minimality of $(k_0,k_1)\in \mathbb{N}^2_{ 0}$.  Hence we conclude that $ k_0=k_1=0$ that is, $1\in J'$ so that $N=0$. Thus we arrive at a contradiction as $\hm_{K_{n}}(K_{1}/J_1,N) \neq 0$.
\end{proof}
\begin{theorem_B'}
Let $r_1, s_1 \in \mathbb{K}^*$ such that  $r_1^{1/2}$ and $s_1$ are multiplicatively independent.. Then the $K_1$-module $M_{K}(f)$ is simple and has GK-dimension $2$.
\end{theorem_B'}
\begin{proof}
    By Lemma \ref{sim4} and  Lemma \ref{bav} it follows that $M_K(f) $ is simple. Moreover,  it embeds as an $ K_1$-module in $ B_1 /J$  and the latter is torsionfree over $ Q'$ as noted in the proof of Theorem~ QNH-1. The theorem now follows in view of Proposition \ref{inequality-gk}.
\end{proof}
\section{Conclusion}
In this article, under suitable restrictions on the parameters, Bernstein-type inequalities have been established for finitely generated modules over the multiparameter quantized algebra $K_n$, which is an iterated ambiskew polynomial ring. The approach relies on the computation of the Krull dimension of the quantum torus $\mathcal{C}_n$ arising as a further localization of $K_n$. The primary focus has been on the case where $s_i=1$ and none of the \(r_i\) is a root of unity, which includes the multiparameter quantum Euclidean space and the quantum Heisenberg enveloping algebra.

By arguments analogous to those used in the proofs of Theorem~\ref{kd-when-si=1} and Theorem~5.2 of \cite{asss}, it can be shown that \(\dim(\mathcal{C}_n)=n+1\) also holds when \(r_i=1\) and none of the \(s_i\) is a root of unity. However, computing the Krull dimension of \(\mathcal{C}_n\) in the more general case where none of the \(r_is_i^{-1}\) is a root of unity appears to be considerably more difficult.

Thus, a natural problem for further investigation is to determine the Krull dimension of \(\mathscr{C}_n\) for more general choices of the parameters in $R$, $S$ and $\Lambda$, thereby obtaining further Bernstein-type inequalities. \par
Furthermore, non-holonomic simple modules of Gelfand–Kirillov dimension $2$ have been explicitly constructed over quantum Heisenberg enveloping algebras, which arise as a subalgebra of $K_1$, has been established under the assumption that the parameters $r_1^{1/2},s_1$ are multiplicatively independent.

 It would be interesting to investigate the existence of non-holonomic simple modules over $K_n$ under the assumption that all the parameters in $R.S$ and $\Lambda$ are multiplicatively independent. In particular, this leads to the question of whether the $K_n$-module $K_n/f K_n$, where
\[
f=(z_0w_1\ldots w_ny_2\ldots y_n)y_1 +1,
\]
is a non-holonomic simple module of Gelfand–Kirillov dimension $2n-1$. Following the ideas of Lemmas~\ref{sim3} and \ref{sim4}, it can be observed that this question reduces to establishing the simplicity of the  $C_n$-module $C_n/{f C_n}$. However, the simplicity of this module cannot be established directly by the arguments employed in Lemma~\ref{sim1}, since it is not clear whether Lemma~\ref{notor} remains valid in this more general setting. Nevertheless, under the additional assumption of holonomicity, the assertion of Lemma~\ref{notor} can be established as follows. More precisely, there  exist no  non-zero $C_n$-module which finitely generated and torsion over the quantum torus $Q$ generated by $z_0^{\pm 1},w_1^{\pm1}, \ldots w_n^{\pm1},y_2^{\pm1},\ldots,y_n^{\pm1}$ and has Gelfand–Kirillov dimension \(n\). Indeed, suppose that $N$ is such a module. As in the proof of Lemma~\ref{notor}, if there exists an unlocalized generator \(y_i\) for some $2\leq i\leq n$ or $z_0$ besides $y_1$, then a contradiction is obtained using Proposition~\ref{mp-result}. Otherwise, by Proposition~\ref{dimfgmod}, there exist $n$ unlocalized generators besides $y_1$, all of which must belong to the set $\{w_1,\ldots,w_n\}$, which again leads to a contradiction. Thus, the main difficulty lies in establishing the simplicity of the  $C_n$-module $C_n/f C_n$ without relying on the holonomicity assumption.

Furthermore, a simpler proof of the Bernstein inequality for the uniparameter quantum Euclidean space $\mathcal{O}_q(\mathfrak{o}\mathbb{K}^{2n+1})$ has been provided in this article. For this algebra $\mathcal{O}_q(\mathfrak{o}\mathbb{K}^{2n+1})$, the existence of non-holonomic simple modules of Gelfand–Kirillov dimension $2n$ remains an interesting problem for further investigation.
\section*{Acknowledgments}
The The first-named autho author would like to thank the Indian Institute of Technology, Kanpur, for the Institute Postdoctoral fellowship that facilitated this research.

\end{document}